\documentclass[a4paper, 11pt]{amsart}
\usepackage{mathptmx, amssymb,amscd,latexsym, eulervm, mathtools}
\usepackage{amsmath}
\usepackage{amsthm}
\usepackage{mathdots}
\usepackage[pagebackref,colorlinks=true,citecolor=violet,linkcolor=blue,urlcolor=blue]{hyperref}
\usepackage[dvipsnames]{xcolor}
\usepackage[onehalfspacing]{setspace}
\usepackage{tabularx}
\usepackage{amsfonts}
\usepackage{paralist}
\usepackage{aliascnt}
\usepackage{blkarray}
\usepackage{mathbbol}
\usepackage[inner=2.4cm,outer=2.4cm, bottom=3.2cm]{geometry}
\usepackage{tikz, tikz-cd}
\usepackage{calligra,mathrsfs}

\usetikzlibrary{matrix}
\usetikzlibrary{arrows,calc}
\allowdisplaybreaks

\newtheorem{theorem}{Theorem}[section]
\newtheorem{headthm}{Theorem}

\newaliascnt{headcor}{headthm}
\newtheorem{headcor}[headcor]{Corollary}
\aliascntresetthe{headcor}

\newaliascnt{lemma}{theorem}
\newtheorem{lemma}[lemma]{Lemma}
\aliascntresetthe{lemma}

\newaliascnt{proposition}{theorem}
\newtheorem{proposition}[proposition]{Proposition}
\aliascntresetthe{proposition}

\newaliascnt{corollary}{theorem}
\newtheorem{corollary}[corollary]{Corollary}
\aliascntresetthe{corollary}

\newaliascnt{claim}{theorem}

\aliascntresetthe{claim}

\theoremstyle{definition}
\newaliascnt{definition}{theorem}
\newtheorem{definition}[definition]{Definition}
\aliascntresetthe{definition}

\newaliascnt{setup}{theorem}
\newtheorem{setup}[setup]{Setup}
\aliascntresetthe{setup}

\newaliascnt{remark}{theorem}
\newtheorem{remark}[remark]{Remark}
\aliascntresetthe{remark}

\newaliascnt{notation}{theorem}
\newtheorem{notation}[notation]{Notation}
\aliascntresetthe{notation}

\newaliascnt{example}{theorem}
\newtheorem{example}[example]{Example}
\aliascntresetthe{example}

\newaliascnt{question}{theorem}

\aliascntresetthe{question}

\def\equationautorefname~#1\null{(#1)\null}
\def\sectionautorefname~#1\null{Section #1\null}
\def\subsectionautorefname~#1\null{\S #1\null}

\DeclareMathOperator{\Sym}{Sym}
\DeclareMathOperator{\Proj}{Proj}
\DeclareMathOperator{\BiProj}{BiProj}
\DeclareMathOperator{\bideg}{bideg}
\DeclareMathOperator{\Spec}{Spec}
\DeclareMathOperator{\Supp}{Supp}
\DeclareMathOperator{\Fitt}{Fitt}

\DeclareMathOperator{\gr}{gr}
\DeclareMathOperator{\Bl}{{\mathcal{B}\ell}}

\newcommand{\IM}{\normalfont\text{Im}}

\DeclareMathOperator{\length}{length}

\newcommand{\mm}{\mathfrak{m}}
\newcommand{\pp}{\mathfrak{p}}
\newcommand{\kk}{\kappa}
\newcommand{\KK}{\mathbb{K}}
\newcommand{\ZZ}{\mathbb{Z}}
\newcommand{\Quot}{{\rm Quot}}

\newcommand{\PP}{{\normalfont\mathbb{P}}}
\newcommand{\OO}{\mathscr{O}}
\newcommand{\GG}{\mathscr{G}}
\newcommand{\KT}{\mathrm{KT}}

\newcommand{\Rees}{\mathscr{R}}
\newcommand{\BR}{e_{\mathrm{BR}}}
\newcommand{\pol}[2]{m_{#1}^{#2}}

\DeclareFontFamily{OT1}{pzc}{}
\DeclareFontShape{OT1}{pzc}{m}{it}{<-> s * [1.100] pzcmi7t}{}
\DeclareMathAlphabet{\mathchanc}{OT1}{pzc}{m}{it}

\DeclareMathOperator{\fSpec}{\mathchanc{Spec}}
\DeclareMathOperator{\fProj}{\mathchanc{Proj}}

\title{Segre numbers of modules and integral dependence}
\author{Yairon Cid-Ruiz}
\address{Department of Mathematics, North Carolina State University, Raleigh, NC 27695, USA}
\email{ycidrui@ncsu.edu}

\date{\today}
\hypersetup{pdftitle={Segre numbers of modules and integral dependence},
	pdfauthor={Yairon Cid-Ruiz},
	pdfsubject={Research manuscript on Segre numbers of modules and integral dependence}}

\begin{document}
	\raggedbottom

	\begin{abstract}
		We define the Segre numbers of a submodule of a finite free module $F$. 
		Over an equidimensional and universally catenary Noetherian local ring, we characterize integral dependence of submodules of $F$ in terms of Segre numbers. 
		Our definition recovers the classical Segre numbers of ideals. 
		Therefore, our theorem extends the integral dependence criterion of Gaffney–Gassler and Polini–Trung–Ulrich–Validashti to the case of modules.
	\end{abstract}
	
	\maketitle
	
	\vspace*{-.7cm}
	
	\section{Introduction}\label{sec:introduction}
	
	In an equidimensional and universally catenary Noetherian local ring $(R,\mm)$, Rees
	\cite{ReesMultiplicity} showed that two $\mm$-primary ideals $I \subseteq J \subset R$ have the same integral closure if and only if they have the same Hilbert--Samuel multiplicity.
	Extensions of Rees' theorem to arbitrary ideals, modules, and graded algebras
	have been studied in commutative algebra, algebraic geometry,
	and singularity theory (see, e.g.,
	\cite{Boger1970,Teissier1973,Teissier1977, ReesModules,KT,KTMixed,GG,GK,FM,SUV,GaffneyRees,Ciuperca2003,UV,UV2011,PTUV,CRRelative2023,CR,CPU,BLQ2024,CRMixedSegre, CRSegreClasses,DRT}).
	
	In the complex analytic setting, Gaffney and Gassler~\cite{GG} extended Rees' theorem to arbitrary ideals by establishing a Principle of Specialization of Integral Dependence. 
	Polini, Trung, Ulrich, and Validashti~\cite{PTUV} proved the corresponding algebraic criterion using the multiplicity sequence.
	For modules of finite colength in positive dimension, Kleiman and Thorup \cite{KT} used the Buchsbaum--Rim multiplicity.
	In this paper, we extend these criteria to arbitrary submodules.
	
	Let $(R,\mm)$ be an equidimensional and universally catenary Noetherian local ring of dimension $d\geq0$, and let $F:=R^r$ with $r\geq1$.
	Let $X:=\Spec(R)$, $D:=d+r-1$ and $S:=\Sym_R(F)$.
	The \emph{Rees algebra} of a submodule $M\subseteq F$ is
	$
	\Rees_R(M) := \IM\bigl(\Sym_R(M)\rightarrow\Sym_R(F)\bigr) \subseteq S.
	$
	For submodules $M\subseteq N\subseteq F$, we say that
	\emph{$M$ is a reduction of $N$}, or that \emph{$N$ is integral over $M$}, if
	$\Rees_R(N)$ is finite over $\Rees_R(M)$.
	We call a submodule $M\subseteq F$ \emph{generically of full rank} if
	$M_\pp=F_\pp$ for every minimal prime $\pp\in\operatorname{Min}(R)$.
	In \autoref{def:segre}, we introduce the \emph{Segre numbers}
	$c_0(M,F),\ldots,c_d(M,F)$ of a submodule $M\subseteq F$.
	Our main result is the following integral dependence criterion.
	
	\begin{headthm}[\autoref{thm_main}]\label{head:criterion}
		Let $M\subseteq N\subseteq F$ be $R$-submodules and assume that $M$ is
		generically of full rank. Then the following conditions are equivalent.
		\begin{enumerate}[\;\;\rm (a)]
			\item $N$ is integral over $M$.
			\item $c_i(M,F)=c_i(N,F)$ for all $0\leq i\leq d$.
			\item $c_i(M,F)\leq c_i(N,F)$ for all $0\leq i\leq d$.
		\end{enumerate}
	\end{headthm}
	
	Our definition of the Segre numbers $c_i(M,F)$ comes from a one-parameter deformation associated to the inclusion $M\subseteq F$.
	This construction is inspired by Fulton's deformation to the normal cone \cite[\S5.1]{Fulton} and the work of Kleiman and Thorup \cite{KT, KTMixed, KTConormal}. 
	Following the conormal geometry of Kleiman--Thorup \cite{KTConormal}, we pull back the Fitting locus to the special fiber.
	This leads to the following definition, which is central to our approach.

	\begin{definition}[Kleiman--Thorup scheme]\label{def:KT-scheme}
		Let $t$ be an indeterminate and identify $X$ with the zero section $t=0$ of $\widehat{X}:= \mathbb{A}_R^1= \Spec(R[t])$. 
		Set $\widehat{M}:=M[t]+tF[t]\subseteq F[t]$, where $M[t]:=M\otimes_R R[t]$ and $F[t]:=F\otimes_R R[t]$.
		Evaluation at $t=0$ maps $\widehat{M}$ onto $M$, and over $t \neq 0$ we have $\widehat{M}[t^{-1}]=F[t,t^{-1}]$.
		We consider the projective deformation 
		$$
		\widehat{b}_M \;:\; \widehat{\mathcal{B}}_M := \Proj\left(\Rees_{R[t]}(\widehat{M})\right) \;\longrightarrow \; \widehat{X}.
		$$
		Over $t\ne0$ this is a projective bundle.
		Let $J_M:=\Fitt_0(F/M)$ be the zeroth Fitting ideal of $F/M$ and regard $V(J_M)=\Spec(R/J_M)$ as a closed subscheme of the zero section of $\widehat{X}$. 
		The \emph{Kleiman--Thorup scheme} of the submodule $M \subseteq F$ is given by the fiber product
		$$
		\KT_M \;:=\; \widehat{\mathcal{B}}_M\times_{\widehat{X}}V(J_M).
		$$
		We have that $\KT_M$ is equidimensional of dimension $D$ when $M\subsetneq F$ (see \autoref{lem:central-fiber}).
	\end{definition}
	
	\begin{definition}[Segre numbers]\label{def:segre}
		For $0\leq i\leq d$, the \emph{$i$-th Segre number} of $M$ in $F$ is
		$$
		c_i(M,F) \; := \; \pol{D}{d-i}(\KT_M),
		$$
		where $\pol{D}{j}$ denotes the $j$-th polar multiplicity with respect to
		$\OO_{\KT_M}(1)$ (see \autoref{subsec:geometry}).
	\end{definition}

	In \autoref{ex:equal-rank}, we show that \autoref{head:criterion} is sharp: we give two submodules with the same generic rank and the same Segre numbers for which integral dependence fails. 
	Nevertheless, for arbitrary submodules, we can easily apply \autoref{head:criterion} after adjoining one variable. 
	Let $z$ be an indeterminate, and set
	$$
	R^{\dagger} \;:=\; R[z]_{(\mm,z)},\qquad F^{\dagger} \;:=\; F\otimes_R R^{\dagger} \qquad\text{and}\qquad
	Q^{\dagger} \;:=\; QR^{\dagger}+zF^{\dagger}\subseteq F^{\dagger}
	$$
	for a submodule $Q \subseteq F$.
	Since $Q^{\dagger}$ agrees with $F^{\dagger}$ on $D(z)$, it is generically of full rank.
	
	\begin{headcor}[\autoref{cor_main}]\label{head:suspension}
		Let $M\subseteq N\subseteq F$ be arbitrary $R$-submodules. Then
		the following conditions are equivalent.
		\begin{enumerate}[\;\;\rm (a)]
			\item $N$ is integral over $M$.
			\item $c_i(M^{\dagger},F^{\dagger})=c_i(N^{\dagger},F^{\dagger})$ for all $1\leq i\leq d+1$.
			\item $c_i(M^{\dagger},F^{\dagger})\leq c_i(N^{\dagger},F^{\dagger})$ for all $1\leq i\leq d+1$.
		\end{enumerate}
	\end{headcor}
	
	Quite importantly, we have the following compatibility results.
	
	\begin{remark}[Ideals -- \autoref{prop:rank-one}]
		When $F=R$, the numbers we introduced in \autoref{def:segre} recover the multiplicity sequence of
		Achilles and Manaresi \cite{AM} in reverse order.
	\end{remark}
	
	\begin{remark}
		When $F=R$, the numbers in \autoref{head:suspension} are the Segre numbers of the ideals themselves.
		More precisely, for every ideal $I\subseteq R$, we have $c_{i+1}(I^{\dagger},R^{\dagger})=c_i(I,R)$ for all $0\leq i\leq d$.
		Thus \autoref{head:suspension} recovers the criterion of \cite{PTUV} for arbitrary ideals.
	\end{remark}
	
	\begin{remark}[Modules of finite colength -- \autoref{prop:BR}]
		Assume $d \ge 1$.
		If $F/M$ has finite length, the only possibly nonzero Segre number is $c_d(M,F)$, which is the Buchsbaum--Rim multiplicity $\BR(M,F)$.
	\end{remark}

	\subsection{Outline of the proof of \autoref{head:criterion}}
	
	In \autoref{head:criterion}, the implication (b) $\Rightarrow$ (c) is clear.
	Following tradition in integral dependence criteria, the implication (a) $\Rightarrow$ (b) will not be difficult to prove. 
	The most challenging point will be to prove (c) $\Rightarrow$ (a). 
	We do this by proving a more precise statement when reduction fails.
	
	The idea comes from our work with Cutkosky \cite[Theorem~B]{CC} on the Principle of Specialization of Integral Dependence. 
	There we showed that, when specializing an ideal to a hypersurface, the largest dimension of the images of the exceptional components mapping into the hypersurface determines a Segre number that strictly increases. 
	Here we use the dimension of the locus where $M$ fails to be a reduction of $N$.
	We define the \emph{nonreduction locus} by
	$$
	\mathcal{N}(M,N) \;:=\;
	\big\{\pp\in X\mid N_\pp\text{ is not integral over }M_\pp\big\}.
	$$
	This locus is closed in $X$.
	If $\mathcal{N}(M,N)$ is nonempty of dimension $s$, we prove that
	$$
	c_{d-s}(M,F) \;>\; c_{d-s}(N,F).
	$$
	The theory of rational equivalence on Noetherian schemes developed by Thorup \cite{Thorup} plays a fundamental role in our approach.
	The proof proceeds in the following four steps:
	\begin{enumerate}[\rm(1)]
		\item \emph{Reduce to a domain.}
		Since $M$ is generically of full rank, the nonreduction locus contains no minimal prime of $R$.
		By \autoref{cor:segre-components} and \autoref{lem:components}, we may work one irreducible component of $X$ at a time. 
		We may thus assume that $R$ is a domain with quotient field $\KK:=\Quot(R)$ and that $M \otimes_R {\KK}=N \otimes_R {\KK}=F \otimes_R {\KK}$.
		
		\item \emph{Compute both sets of Segre numbers on the same space.}
		Over $W:=D(t)\subseteq\widehat{X}$, the projective deformations $\widehat{\mathcal{B}}_M$ and $\widehat{\mathcal{B}}_N$ both restrict to		$\PP^{r-1}_W$. 
		The \emph{common graph} of $\widehat{M}$ and $\widehat{N}$ is the closure
		$$
		\widehat{\Gamma}_{M,N} \;:=\; \overline{\IM\left(\Delta_W\right)}
		\;\subseteq\; \widehat{\mathcal{B}}_M\times_{\widehat{X}}\widehat{\mathcal{B}}_N
		$$
		of the image of the diagonal morphism $\Delta_W : \PP_W^{r-1} \rightarrow \PP_W^{r-1} \times_W \PP_W^{r-1}$. 
		In \autoref{prop:common-graph}, we show that the fundamental cycles $\left[\KT_M\right]$ and $\left[\KT_N\right]$ can naturally be computed by pushing forward a cycle on the common graph $\widehat{\Gamma}_{M,N}$.
		
		\item \emph{Compare the two hyperplane classes.}
		Let $L_M$ and $L_N$ be the line bundles on $\widehat{\Gamma}_{M,N}$ given as the pullbacks of $\OO_{\widehat{\mathcal{B}}_M}(1)$ and $\OO_{\widehat{\mathcal{B}}_N}(1)$, respectively.
		We show there is an effective Cartier divisor $E$ on $\widehat{\Gamma}_{M,N}$ such that $L_N \cong L_M \otimes \OO_{\widehat{\Gamma}_{M,N}}(E)$ and that $\mathcal{N}(M,N) = \widehat{b}(E)$, where $\widehat{b} : \widehat{\Gamma}_{M,N} \rightarrow \widehat{X}$ is the natural projection (see \autoref{lem:graph-blowups} and \autoref{prop:common-graph}). 
		This already settles the implication (a) $\Rightarrow$ (b) in \autoref{head:criterion}.
		Indeed, if $\mathcal{N}(M,N) = \varnothing$, then $E=0$ and so $L_N \cong L_M$, which leads to the equalities $c_i(M, F) = c_i(N, F)$ (see \autoref{prop:module-intersection}).
		
		\item \emph{Use the dimension of the nonreduction locus.}
		Assume that $\mathcal{N}(M,N) \neq \varnothing$ and let $s:=\dim\left(\mathcal{N}(M,N)\right)$. 
		In \autoref{prop:segre-comparison}, we show the strict inequality $c_{d-s}(M, F) - c_{d-s}(N,F) > 0$. 
		This is the most technical part of the paper, and exploiting the divisor $E$ is the most important tool there.
	\end{enumerate}
	
	\medskip
	\noindent
	\textbf{Organization.}
	In \autoref{sec:basic-tools}, we recall Thorup's theory of rational equivalence and Kleiman--Thorup's notion of polar multiplicities.
	In \autoref{sec:construction}, we introduce and study the Kleiman--Thorup scheme and the Segre numbers of a submodule.
	In \autoref{sec:general-proof}, we prove \autoref{head:criterion} and \autoref{head:suspension}.
	
	\section{Basic tools}\label{sec:basic-tools}
	
	In this section, we recall some basic tools and fix convenient notation. 
	Throughout the paper, we use the following setup.	
	
	\begin{setup}\label{setup:local}
		Let $(R,\mm,\kk)$ be an equidimensional and universally catenary
		Noetherian local ring of dimension $d\geq0$ with maximal ideal $\mm$ and residue field $\kappa = R/\mm$.
		Set $X:=\Spec(R)$ and $U:=X\setminus\{\mm\}$.
	\end{setup}
	
	By Ratliff's theorem, equidimensionality and universal catenarity of $R$ are equivalent to formal equidimensionality \cite[\href{https://stacks.math.columbia.edu/tag/0AW6}{Tag~0AW6}]{Stacks}, \cite[Corollary~B.4.3]{SH}.

	As in \cite[\S2]{CC}, we set $Z_{\leq j}(X):=\bigoplus_{a=0}^jZ_a(X)$
	and define $e_j:Z_{\leq j}(X)\to\mathbb{Z}$ by
	$$
	e_j\!\left(\sum_\pp n_\pp[V(\pp)]\right)
	\;:=\; \sum_{\dim(R/\pp)=j}n_\pp e(R/\pp).
	$$
	
	\subsection{Intersection Theory and Rational Equivalence}\label{subsec:thorup}
	We recall the basic facts that we will need from the theory of rational equivalence on Noetherian schemes developed by Thorup \cite{Thorup}.
	Since $X$ is universally catenary, we can also draw on the extensive treatment of rational equivalence in \cite[\href{https://stacks.math.columbia.edu/tag/02QK}{Tag~02QK}]{Stacks}.
	We shall freely use both of these fundamental references when dealing with rational equivalence on schemes over $X$.
	
	For any integral closed subscheme $V \subset X$, we use the topological grading $\delta_{\mathrm{top}}(V):=\dim(V)$ on $X$ as in \cite[\S2.2]{CC}. 
	Let $Y$ be a scheme of finite type over $X$.
	On $Y$, we use the induced grading	(see \cite[Definition~3.1 and Lemma~3.4]{Thorup}, \cite[Tags~\href{https://stacks.math.columbia.edu/tag/0ECF}{0ECF} and~\href{https://stacks.math.columbia.edu/tag/02JW}{02JW}]{Stacks}).
	For an integral closed subscheme $W\subseteq Y$ whose image has	closure $V\subseteq X$, it is given by
	$$
	\delta_{X,\mathrm{top}}(W)
	\;:=\; \operatorname{trdeg}_{\kappa(V)}(\kappa(W))+\dim(V).
	$$
	If $Y$ is proper over $X$, this equals $\dim(W)$ by
	\cite[Proposition~4.3(1)]{Thorup}, \cite[\href{https://stacks.math.columbia.edu/tag/02JX}{Tag~02JX}]{Stacks}.
	We write $Z_j(Y)$ for the group of
	$j$-cycles with respect to this grading and $A_j(Y/X)$ for its quotient by Thorup's rational
	equivalence (see \cite[Definitions~3.8 and~6.3, Note~6.6]{Thorup}, \cite[Tags~\href{https://stacks.math.columbia.edu/tag/02QR}{02QR} and~\href{https://stacks.math.columbia.edu/tag/02RW}{02RW}]{Stacks}).
	For a coherent sheaf $\mathscr{F}$  on $Y$, we write $[\mathscr{F}]$ for its fundamental cycle.
	For a closed subscheme $Y'\subseteq Y$, we write
	$[Y']:=[\OO_{Y'}]$.
	Proper pushforward and flat pullback are defined on these groups by
	\cite[Definition~2.3 and Proposition~6.5]{Thorup}, \cite[Tags~\href{https://stacks.math.columbia.edu/tag/02R4}{02R4}, \href{https://stacks.math.columbia.edu/tag/02S2}{02S2}, \href{https://stacks.math.columbia.edu/tag/02RB}{02RB} and~\href{https://stacks.math.columbia.edu/tag/02S1}{02S1}]{Stacks}.
	
	\begin{notation}\label{rem:cycle-parts}
		Following Kleiman and Thorup \cite{KT,KTMixed}, we consider the parts of a cycle dominated by a subset.
		Let $\alpha=\sum_i n_i[V_i]$ be a cycle on $Y$, and let $\eta_i$ be the generic point of $V_i$.
		For a subset $W\subseteq Y$, we call $\alpha^W:=\sum_{\eta_i\in W}n_i[V_i]$ the \emph{$W$-part} of $\alpha$.
		If $f:Y\to Y'$ is proper and $W'\subseteq Y'$,
		then $f_*(\alpha^{f^{-1}(W')})=(f_*(\alpha))^{W'}$ by the definition of proper pushforward.
	\end{notation}
	\begin{notation}
		When computing intersection products, we freely use the same notation for line bundles and their pullbacks.
		For instance, if $f:Z\to Y$ is a morphism and $L$ is a line bundle on $Y$, we write $L$ for $f^*(L)$ on $Z$.
		We follow the same convention for first Chern classes and zero schemes of sections.
	\end{notation}

	Let $E$ be an effective Cartier divisor on $Y$. For a closed subset $Z\subseteq Y$ and a $j$-cycle $\alpha$ on $Z$, we~denote~by
	$$
	E\cdot\alpha \;\in\; A_{j-1}\bigl((|E|\cap Z)/X\bigr)
	$$
	the intersection product of $E$ with $\alpha$
	(see \cite[Definition~7.2]{Thorup}, \cite[\href{https://stacks.math.columbia.edu/tag/02T8}{Tag~02T8}]{Stacks}).
	We freely use the commutativity of intersection products
	\cite[Note~7.9]{Thorup}, \cite[Tags~\href{https://stacks.math.columbia.edu/tag/0B72}{0B72} and~\href{https://stacks.math.columbia.edu/tag/0B73}{0B73}]{Stacks}
	and the projection formula \cite[\href{https://stacks.math.columbia.edu/tag/02TA}{Tag~02TA}]{Stacks}
	(cf.\ \cite[Lemma~5.10(1) and Proposition~5.15]{Thorup}).

	\begin{remark}[Localization]
		\label{rem_localization}
			Let $\pp\in X$, set $s:=\dim(R/\pp)$ and write $X_\pp:=\Spec(R_\pp)$ and $Y_\pp:=Y\times_X X_\pp$.
		Since $\dim(R_\pp/\mathfrak{q}R_\pp)=\dim(R/\mathfrak{q})-s$ for every prime $\mathfrak{q}\subseteq\pp$, localization at $\pp$ induces a homomorphism of Chow groups
		\cite[Tags~\href{https://stacks.math.columbia.edu/tag/0FVG}{0FVG} and~\href{https://stacks.math.columbia.edu/tag/0FVJ}{0FVJ}]{Stacks}
		$$
		A_j(Y/X) \;\longrightarrow\; A_{j-s}(Y_\pp/X_\pp), \qquad \alpha \;\longmapsto\; \alpha_\pp.
		$$
		Localization commutes with the formation of fundamental cycles, proper pushforward and intersection with first Chern classes
		\cite[Tags~\href{https://stacks.math.columbia.edu/tag/0FVI}{0FVI}, \href{https://stacks.math.columbia.edu/tag/0FVL}{0FVL} and~\href{https://stacks.math.columbia.edu/tag/0FVM}{0FVM}]{Stacks}.
		For $\alpha\in A_j(Z/X)$, we also have
		$$
		(E\cdot\alpha)_\pp \;=\; E_\pp\cdot\alpha_\pp
		\qquad\text{in}\qquad A_{j-s-1}\bigl((|E_\pp|\cap Z_\pp)/X_\pp\bigr).
		$$
		Indeed, by \cite[Tags~\href{https://stacks.math.columbia.edu/tag/02T8}{02T8} and~\href{https://stacks.math.columbia.edu/tag/02TO}{02TO}]{Stacks}, it suffices to consider $\alpha=[W]$ for an integral closed subscheme $W\subseteq Z$.
		If $W\not\subseteq |E|$, the equality follows from compatibility with fundamental cycles, and if $W\subseteq |E|$, it follows from compatibility with first Chern classes and proper pushforward.
	\end{remark}

\begin{remark}[Intersection products]
	We use the following convention for local intersection degrees.
	Let $\pi\colon Y\to X$ be a proper morphism and set $Y_0:=Y\times_X\Spec(\kappa)$.
	Since $Y_0$ is proper over $\kappa$, its structure morphism $\pi_0\colon Y_0\to\Spec(\kappa)$ induces the usual degree homomorphism
	$$
	\deg_\kappa\colon\; A_0\left(Y_0\right) \;\xrightarrow{\;(\pi_0)_*\;}\; A_0\left(\Spec(\kappa)\right) \;\cong\; \ZZ
	$$
	(see \cite[Definition~1.4]{Fulton}).
	For a class $\beta\in A_0(Y_0)$ represented by a zero-cycle $\sum_V n_V[V]$, we write
	$$
	\int_Y\beta \;:=\; \deg_\kappa(\beta)
	\;=\; \sum_V n_V\left[R(V):\kappa\right].
	$$
	This integer is independent of the choice of a representative since proper pushforward preserves rational equivalence.	
\end{remark}

	\subsection{Polar multiplicities}\label{subsec:geometry}

	We recall the polar multiplicities of Kleiman and Thorup \cite{KT,KTMixed}, following the results and exposition in \cite{CR}. 
	
	Let $B$ be a standard graded algebra over $R=B_0$,	set $P:=\Proj(B)$, and let $p:P\to X$ be the natural projection. 
	Let $\mathcal{M}$ be a finitely generated graded $B$-module and let $\mathscr{F}:=\widetilde{\mathcal{M}}$	be the corresponding coherent sheaf on $P$. 
	Write $Z:=P\times_X\Spec(\kk)$
	for the closed fiber and $\mathscr{I}_Z:=\mm\OO_P$ for its ideal sheaf.
	Consider the normal cone $C:=C_ZP=\fSpec_P\bigl(\gr_{\mathscr{I}_Z}(\OO_P)\bigr)$
	and its projective completion
	$$
	\mathcal{G}:=\PP(C\oplus 1):=\fProj_P\bigl(\gr_{\mathscr{I}_Z}(\OO_P)[z]\bigr),
	$$
	where $z$ has degree one (see \cite[Appendix~B.5]{Fulton}).
	Let $\mathcal{G}_{\mathscr{F}}$ be the coherent sheaf on $\mathcal{G}$
	associated to $\gr_{\mathscr{I}_Z}(\mathscr{F})[z]$.
	Write $h:=c_1(\OO_P(1))$.
	For $D\geq\dim\bigl(\Supp(\mathscr{F})\bigr)$ and $0\leq i\leq D$,
	the corresponding \emph{polar multiplicity} is
	$$
	m_D^i(\mathcal{M}) \;=\; m_D^i(\mathscr{F}) \;:=\;
	\int_{\mathcal{G}} c_1\bigl(\OO_{\mathcal{G}}(1)\bigr)^i
	h^{D-i}\cdot[\mathcal{G}_{\mathscr{F}}].
	$$
	By associativity \cite[Corollary~2.6]{CR}, these numbers depend only on
	$[\mathscr{F}]$. For a closed subscheme $W\subseteq P$ of dimension at most $D$,
	we write $m_D^i(W):=m_D^i(\OO_W)$.

	We can also read the polar multiplicities from a bivariate Hilbert polynomial (see \cite[Lemma~2.4]{CR}). 
	For $v,n\gg0$, we have
	$$
		\length_R\bigl(\mathcal{M}_v/\mm^{n+1}\mathcal{M}_v\bigr)
		\;=\; \sum_{i=0}^D m_D^i(\mathcal{M})\frac{v^{D-i}n^i}{(D-i)!\,i!}
		\;+\; \text{(lower degree terms)}.
	$$
	Since $\mathcal{G}$ is projective over $\kk$, the defining intersection number can be computed over $\kk$.
	In the following lemma, we use the results of \autoref{subsec:thorup} to express the polar multiplicities of $P$ as intersection numbers on the blow-up $\Bl_Z(P)$.

	\begin{lemma}\label{prop:thorup-polar}
		Let $D \ge \dim(P)$.
		Consider the blow-up $\widetilde{P}:=\Bl_Z(P)$, let $E_\mm$ be the exceptional divisor on $\widetilde{P}$, and set $h_\mm = c_1\left(\OO_{\widetilde{P}}(-E_\mm)\right)$.
		Then we have the equalities
		$$
		m_D^i(P) \;=\; \int_{\widetilde{P}} h^{D-i}\, h_\mm^{i-1}\, E_\mm \cdot \big[\widetilde{P}\big] \qquad \text{for} \qquad 1 \leq i \leq D
		$$
		and
		$$
		m_D^0(P) \;=\; \int_P h^D\cdot \big[P\big]^Z.
		$$
	\end{lemma}
	\begin{proof}
		The definition of polar multiplicities given in \cite[\S8]{KT} does not use the completion of the normal cone and uses these formulas.
		To obtain them from the definition above, apply \cite[(4.4.4) and (4.5.2)]{KTMixed} with the trivial line bundle on $P$ and use the projection formula for $h^{D-i}$.
	\end{proof}

	\section{Kleiman--Thorup schemes and Segre numbers}\label{sec:construction}
	
	In this section, we introduce and study Kleiman--Thorup schemes and Segre numbers, the main objects of this paper. 
	We fix the following setup throughout this section.
	
	\begin{setup}\label{setup:modules}
		Assume \autoref{setup:local}. Let $F:=R^r$ with $r\geq1$, and set $D:=d+r-1$ and
		$S:=\Sym_R(F)$, so that $\Proj(S)=\PP_X^{r-1}$.
		For $M\subseteq F$, set $M^v:=\Rees_R(M)_v\subseteq S_v$. With the notation
		of \autoref{def:KT-scheme}, write
		$b_M:\mathcal{B}_M:=\Proj(\Rees_R(M))\to X$ and
		$\widehat{b}_M:\widehat{\mathcal{B}}_M:=\Proj(\Rees_{R[t]}(\widehat{M}))\to\widehat{X}$.
	\end{setup}
	
	We call $\Rees_{R[t]}(\widehat{M})$ the \emph{deformation algebra} of $M\subseteq F$, and $\widehat{b}_M^{-1}(X) = \widehat{\mathcal{B}}_M \times_{\widehat{X}} X$ the \emph{special fiber} of the projective deformation $\widehat{b}_M$.
	The homogeneous coordinate ring of the special fiber is
	$$
	\GG_M \;:=\; \Rees_{R[t]}(\widehat{M})/t\Rees_{R[t]}(\widehat{M}).
	$$ 
	By base change for $\Proj$, we get
	$$
	\KT_M \;=\; \Proj(C_M) \qquad\text{where}\qquad C_M \;:=\; \GG_M/J_M\GG_M.
	$$
	By base change for Fitting ideals (see, e.g., \cite[\S20.2]{Eisenbud}), we have the equality of ideals
	$$
	\left(t,\Fitt_0(F[t]/\widehat{M})\right) \;=\; \left(t,J_M\right).
	$$
	Since $t \cdot F[t]/\widehat{M} = 0$, we also have the equality of radicals 
	$$
	\sqrt{\Fitt_0(F[t]/\widehat{M})} = \sqrt{\left(t, J_M\right)}.
	$$
\begin{remark}
	Kleiman and Thorup \cite[(1.1)]{KTConormal}  considered the pullback of the Fitting locus to the Proj of the Rees algebra of a module; for instance, the pullback
	$$
	F_{\widehat{M}} \;:=\; \Proj\big(\Rees_{R[t]}(\widehat{M})\big) \times_{\widehat{X}} V\big(\Fitt_0(F[t]/\widehat{M})\big).
	$$
	Therefore $\KT_M = F_{\widehat{M}} \times_{\widehat{X}} X$  is the restriction of $F_{\widehat{M}}$ to the special fiber of $\widehat{\mathcal{B}}_M$.
\end{remark}

The next lemma gives a decomposition for the graded components of $\GG_M$.
	
	\begin{lemma}\label{lem:central}
		The following statements hold:
		\begin{enumerate}[\rm (i)]
			\item For all $v \ge 0$, we have the decomposition
			$$
			\big[\GG_M\big]_v \;\cong\; M^v \;\oplus\;
			\bigoplus_{j=0}^{v-1}\frac{M^jS_{v-j}}{M^{j+1}S_{v-j-1}}.
			$$
			\item The second summand is $[K_M]_v$, where $K_M$ is the ideal of $\GG_M$ generated by the classes of $tF$. 
			Moreover, we have $J_MK_M=0$.
			\item Projection to the first summand yields the following graded short exact sequence
			$$
			0\longrightarrow K_M\longrightarrow \GG_M\longrightarrow \Rees_R(M)
			\longrightarrow0.
			$$
		\end{enumerate}		
	\end{lemma}
	\begin{proof}
		(i)		
		Fix $v\geq0$.
		Let $B_j:=M^{v-j}S_j \subseteq S_v$ for $0\leq j\leq v$.
		We have that $B_j \subseteq B_{j+1}$ because $M\subseteq F$.
		Moreover, we obtain 
		$$
		\Rees_{R[t]}\big(\widehat{M}\big)_v \;=\; \big(\widehat{M}\big)^v \;=\; \bigoplus_{j\geq 0} t^j B_j, \qquad \text{where}
		\qquad B_j=S_v\; \text{ for } \;j\geq v .
		$$
		Thus modulo $t\Rees_{R[t]}(\widehat{M})$, we get 
		$$
		\big[\GG_M\big]_v \;=\; B_0 \;\oplus\; \bigoplus_{j \ge 1} \frac{B_{j}}{B_{j-1}}t^j \;\cong\; M^v \;\oplus\; \bigoplus_{j=1}^{v} \frac{B_j}{B_{j-1}}.
		$$
		This shows the claimed decomposition. 
			
		(ii) The graded part of degree $v\ge 1$ of the ideal $tF \Rees_{R[t]}(\widehat{M})$ is given by 
		$$
		\left[tF \Rees_{R[t]}(\widehat{M})\right]_v \;=\; \bigoplus_{j\geq 1} t^j B_j.
		$$
		This yields the equality $[K_M]_v=\bigoplus_{j=0}^{v-1}\frac{M^jS_{v-j}}{M^{j+1}S_{v-j-1}}$.
		Since $J_M F \subset M$, we obtain $J_MK_M = 0$.
		
		(iii) This part follows from parts (i) and (ii).
	\end{proof}
	
	The following lemma provides some necessary dimension computations. 
		
	\begin{lemma}\label{lem:central-fiber}
		The following statements hold:
		\begin{enumerate}[\rm (i)]
			\item The special fiber $\widehat{b}_M^{-1}(X)=\Proj(\GG_M)$ is an effective Cartier divisor and is equidimensional of dimension $D$.
			\item If $M\ne F$, the Kleiman--Thorup scheme $\KT_M$ is nonempty and equidimensional of dimension $D$. If $M=F$, then $\KT_M$ is empty.
		\end{enumerate}		 
	\end{lemma}
	\begin{proof}
		(i)
		The parameter $t$ is regular on $\Rees_{R[t]}(\widehat{M})\subseteq S[t]$.
		Over $W=D(t)$, we have $\widehat{\mathcal{B}}_M \times_{\widehat{X}} W \cong \PP_W^{r-1}$.
		Thus we get that $\widehat{\mathcal{B}}_M$ is equidimensional of dimension $D + 1 = (d+1)+(r-1)$ (alternatively, see \cite[Proposition~2.2 and its proof]{RAM_SUV}).
		It now follows that the effective Cartier divisor $\widehat{b}_M^{-1}(X)$ is equidimensional of dimension $D$.
		
		(ii) If $M=F$, then $J_M=R$ and hence $\KT_M$ is empty.
		Suppose that $M\ne F$.
		Since $\sqrt{\Fitt_0(F[t]/\widehat{M})} = \sqrt{(t,J_M)}$, $\KT_M$ and $F_{\widehat{M}}$ have the same	reduced scheme structure.
		As $R[t]_{(\mm,t)}/(t) \cong R$, we may localize at $(\mm,t)$ without changing $\KT_M$.
		The local ring $R[t]_{(\mm,t)}$ is universally catenary and		equidimensional of dimension $d+1$.
		Thus the assertion follows from	\cite[Corollary~(1.2)(1)(a), (2)]{KTConormal}.
	\end{proof}
	
	For each $\pp\in\operatorname{Min}(R)$, set
	$w_\pp:=\length_{R_\pp}(R_\pp)$ and consider the specialization
	$$
	\mathfrak{s}_\pp(M) \;:=\; \IM\bigl(M/\pp M\longrightarrow F/\pp F\bigr).
	$$
	If $M$ is generically of full rank, then so is $\mathfrak{s}_\pp(M)\subseteq F/\pp F$ over $R/\pp$.
	The components of $\mathcal{B}_M = \Proj(\Rees_R(M))$ are given by $\mathcal{B}_{\mathfrak{s}_\pp(M)} = \Proj(\Rees_{R/\pp}(\mathfrak{s}_\pp(M)))$.
	Indeed, we have the surjections 
	$$
	\Rees_R(M) \;\twoheadrightarrow\; \Rees_{R/\pp}(\mathfrak{s}_\pp(M)) \;\cong\; \frac{\Rees_R(M)}{\Rees_R(M) \cap \pp S}
	$$
	and the intersection of their kernels is nilpotent. 

	\begin{remark}
		\label{rem_cyc_blowup}
		If $M$ is generically of full rank, then 
		$$
		\big[\mathcal{B}_M\big] \;=\; \sum_{\pp \in {\rm Min}(R)} w_\pp \left[\mathcal{B}_{\mathfrak{s}_\pp(M)}\right]
		$$
		and, in particular, $\mathcal{B}_M$ is equidimensional of dimension $D$.
	\end{remark}

	After the previous preparatory results, we arrive at the following proposition which gives a decomposition of cycles that is fundamental to our approach. 
	
	\begin{proposition}\label{prop:segre-cycle}
		Suppose that $M$ is generically of full rank. 
		Then the following statements hold:
		\begin{enumerate}[\rm (i)]
			\item We have the equalities of cycles 
			$$
			\big[\KT_M\big] \;=\; \big[\widehat{b}_M^{-1}(X)\big]^{\KT_M} \;=\; \big[\widetilde{K_M}\big].
			$$
			\item We have the decomposition
			$$
			\big[\widehat{b}_M^{-1}(X)\big] \;=\; \big[\mathcal{B}_M\big] \;+\; \big[\KT_M\big].
			$$
		\end{enumerate}		
	\end{proposition}
	\begin{proof}
	From \autoref{lem:central}, \autoref{lem:central-fiber} and the fact that $\mathcal{B}_M$ is equidimensional of dimension $D$, we obtain the decomposition
	$$
	\big[\widehat{b}_M^{-1}(X)\big] \;=\; \big[\mathcal{B}_M\big] \;+\; \big[\widetilde{K_M}\big]_D.
	$$	
	Since $J_M K_M = 0$, we obtain set-theoretically
	$$
	\widehat{b}_M^{-1}(X) \;=\; \mathcal{B}_M \,\cup\, \KT_M \qquad\text{and}\qquad \Supp\big(\widetilde{K_M}\big) \;\subseteq\; \KT_M.
	$$
	Let $C$ be an irreducible component of $\widehat{b}_M^{-1}(X)$ and $\pp \in X$ be the generic point of $\widehat{b}_M(C)$.
	If $C \subseteq \mathcal{B}_M$, then $\pp$ is a minimal prime (since $M$ is generically of full rank).
	On the other hand,  if $C \subseteq \KT_M$, then $\pp \in V(J_M)$, and so $\pp$ cannot be a minimal prime (since $M$ is generically of full rank).
	Therefore, $\mathcal{B}_M$ and $\KT_M$ share no irreducible component.
	It then follows that 
	$$
	\big[\widetilde{K_M}\big]_D \;=\; \big[\widetilde{K_M}\big] \;=\; \big[\KT_M\big] \;=\; \big[\widehat{b}_M^{-1}(X)\big]^{\KT_M}.
	$$
	This completes the proof of the proposition.
	\end{proof}

	We have the vanishing 
	$$
	m_D^j\big(\KT_M\big) \;=\; 0 \qquad \text{for} \qquad j > d
	$$
	(see \cite[Lemma 4.2]{CR}).
	When $M$ is generically of full rank, by \autoref{def:segre}, \autoref{prop:segre-cycle} and polar
	additivity \cite[Theorem~2.5]{CR}, for $0\leq i\leq d$, we have
	$$
	c_i(M,F) \;=\; \pol{D}{d-i}\big(\KT_M\big)	\;=\; \pol{D}{d-i}\big(\widehat{b}_M^{-1}(X)\big)-\pol{D}{d-i}\big(\mathcal{B}_M\big).
	$$
		Applying \autoref{prop:thorup-polar} to $\KT_M$ gives the following	intersection formulas for the Segre numbers of \autoref{def:segre}.

	\begin{lemma}\label{cor:ordinary-intersections}
		Consider the blow-up $\pi_M:P_M=\Bl_{\mm\OO_{\KT_M}}(\KT_M)\to\KT_M$ and denote by $E_\mm$ its exceptional divisor. 
		Set	$h_{\KT_M}:=c_1(\OO_{\KT_M}(1))$ and			$h_\mm:=c_1(\OO_{P_M}(-E_\mm))$. 
		Then we have the equalities
		$$
		c_i(M,F) \;=\; \int_{P_M}h_{\KT_M}^{r+i-1} \, h_\mm^{d-i-1}\, E_\mm \cdot [P_M] \qquad \text{for} \qquad 0\leq i<d
		$$
		and
		$$ 	
		c_d(M,F) \;=\; \int_{\KT_M}h_{\KT_M}^D\cdot[\KT_M]^{\widehat{b}_M^{-1}(\{\mm\})}.
		$$
	\end{lemma}
		
	The corollary below gives a decomposition of the fundamental cycles of Kleiman--Thorup schemes. 
	
	\begin{corollary}\label{cor:segre-components}
		Suppose that $M$ is generically of full rank.
		Then the following statements hold:
		\begin{enumerate}[\rm (i)]
			\item We have the equality of cycles
			$$
			\big[\KT_M\big] \;=\; \sum_{\pp \in {\rm Min}(R)} w_\pp \big[\KT_{\mathfrak{s}_\pp(M)}\big].
			$$
			\item We have the equality
			$$
			c_i(M, F) \;=\; \sum_{\pp \in {\rm Min}(R)} w_\pp \, c_i\big(\mathfrak{s}_\pp(M), F/\pp F\big)
			$$
			for all $0 \le i \le d$.
		\end{enumerate}
	 
	\end{corollary}
	\begin{proof}
		(i)	The minimal primes of $R[t]$ are of the form $\pp R[t]$ with $\pp \in {\rm Min}(R)$.
		Since we have that $\length_{R[t]_{\pp R[t]}}(R[t]_{\pp R[t]}) = \length_{R_\pp}(R_\pp)$ and $\widehat{M} \subset F[t]$ is generically of full rank, it follows that
		$$
		\big[\widehat{\mathcal{B}}_M\big] \;=\; \sum_{\pp \in {\rm Min}(R)} w_\pp \big[\widehat{\mathcal{B}}_{\mathfrak{s}_\pp(M)}\big]
		$$  
		(see \autoref{rem_cyc_blowup}).
		Intersecting this decomposition with the divisor determined by $t$ yields the equality
		$$
		\big[\widehat{b}_M^{-1}(X)\big] \;=\; \sum_{\pp \in {\rm Min}(R)} w_\pp \big[\widehat{b}_{\mathfrak{s}_\pp(M)}^{-1}(V(\pp))\big]
		$$
		(see \cite[Lemmas~1.7.2 and A.2.7]{Fulton}).
		Finally, by \autoref{prop:segre-cycle}, the claimed equality follows by taking the parts in $\KT_M$.
		
		(ii) This part follows from part (i) and the additivity of polar multiplicities \cite[Theorem~2.5]{CR}. 
	\end{proof}

	Finally, we close this section with the following compatibility results.
	
	\begin{lemma}[The case of ideals]\label{prop:rank-one}
		When $M=I$ is an ideal, the Segre numbers $c_i(I,R)$ of \autoref{def:segre} coincide with the ones defined in \cite{PTUV} (i.e., the multiplicity sequence of Achilles and Manaresi \cite{AM} in reverse order).
	\end{lemma}
	\begin{proof}
		By construction, we have that 
		$$
		C_I \;=\; \gr_{(I,t)}(R[t]) \;\cong\; \gr_I(R)[u], 
		$$
		where $u = t^\star$ is an indeterminate given as the initial form of $t$.
		So the claim of the lemma follows (see \cite[\S6]{CPU}).
	\end{proof}

	\begin{lemma}[Finite colength]\label{prop:BR}
		Assume $d \ge 1$.
		If $F/M$ has finite length, then $c_i(M,F)=0$ for $i<d$ and
		$c_d(M,F)=\BR(M,F)$.
	\end{lemma}
	\begin{proof}
		By \autoref{prop:segre-cycle}, we obtain 
		$
		c_i(M, F) = m_D^{d-i}(\KT_M) = m_D^{d-i}(K_M).
		$
		For every $v\geq1$, consider the filtration
		$$
		M^v \;\subseteq\; M^{v-1}S_1 \;\subseteq\; \cdots
		\;\subseteq\; MS_{v-1}\; \subseteq \; S_v.
		$$
		The successive quotients are precisely the direct
		summands of $[K_M]_v$ in \autoref{lem:central}. 
		Therefore
		$$
		\length_R\left([K_M]_v\right) \;=\; \length_R\left(S_v/M^v\right).
		$$
		Since $\mm^c \cdot K_M = 0$ for $c \gg 0$, the Hilbert polynomial in \autoref{subsec:geometry} implies that $c_i(M, F) = m_D^{d-i}(K_M) = 0$ for $i < d$ and that
		\begin{align*}
			c_d(M, F) &\;=\; m_D^0(K_M) \\
								&\;=\; \lim\limits_{v \to \infty} \frac{\length_R\left([K_M]_v\right)}{v^D/D!} \\
								&\;=\; \lim\limits_{v \to \infty} \frac{\length_R\left(S_v/M^v\right)}{v^D/D!} \\
								&\;=\; \BR(M,F)
		\end{align*}
		(see \cite[Proposition 2.10(i)]{CR}).
		This concludes the proof of the lemma. 	
	\end{proof}

	\section{Proof of the integral dependence criterion}\label{sec:general-proof}
	
	In this section, we prove \autoref{head:criterion} and \autoref{head:suspension}.
	Assume \autoref{setup:modules} and let $M\subseteq N\subseteq F$ be $R$-submodules.
	Recall that the \emph{nonreduction locus} is
	$$
	\mathcal{N}(M,N) \;:=\; \big\{\pp\in X\mid N_\pp\text{ is not integral over }M_\pp\big\}.
	$$
	Consider the closed subscheme
	$$
	Z_{M,N} \;:=\; \Proj\bigl(\Rees_R(N)/M\Rees_R(N)\bigr) \;\subseteq\; \mathcal{B}_N,
	$$
	here we consider $M$ inside the degree one part $N \cong \Rees_R(N)_1$.
	For $\pp\in X$, $M_\pp$ is a reduction of $N_\pp$ if and only if $N_\pp^v=M_\pp N_\pp^{v-1}$ for $v\gg0$.
	By Nakayama's lemma, this is equivalent to the fiber $Z_{M,N}\times_X\Spec(\kappa(\pp))$ being empty.
	Therefore, we obtain the equality
	$$
	\mathcal{N}(M,N) \;=\; b_N(Z_{M,N}).
	$$
	In particular, $\mathcal{N}(M,N)$ is closed since $b_N$ is projective.

	The next lemma and \autoref{cor:segre-components} reduce the proof of \autoref{head:criterion} to the case of a domain.
	
	\begin{lemma}\label{lem:components}
		We have the set-theoretical equality
		$$
		\mathcal{N}(M,N) \;=\; \bigcup_{\pp\in\operatorname{Min}(R)}
		\mathcal{N}\bigl(\mathfrak{s}_\pp(M),\mathfrak{s}_\pp(N)\bigr).
		$$
	\end{lemma}
	\begin{proof}
		As observed before \autoref{rem_cyc_blowup}, we have set-theoretically
		$$
		\mathcal{B}_N \;=\; \bigcup_{\pp\in\operatorname{Min}(R)}\mathcal{B}_{\mathfrak{s}_\pp(N)}.
		$$
		For each $\pp\in\operatorname{Min}(R)$, the natural surjection
		$\Rees_R(N)\twoheadrightarrow\Rees_{R/\pp}(\mathfrak{s}_\pp(N))$ maps $M$ onto $\mathfrak{s}_\pp(M)$.
		Therefore, we have the equality of closed subschemes
		$$
		Z_{M,N}\cap\mathcal{B}_{\mathfrak{s}_\pp(N)} \;=\; Z_{\mathfrak{s}_\pp(M),\mathfrak{s}_\pp(N)}.
		$$
		Finally, the assertion follows by taking images under $b_N$.
	\end{proof}
	
	We now prove \autoref{head:criterion} using the results over a domain established in \autoref{subsec:domain-case} below.
	
	\begin{theorem}\label{thm_main}
		Assume \autoref{setup:modules}. 
		Let $M\subseteq N\subseteq F$ be submodules such that
		$M$ is generically of full rank. Then the following conditions are equivalent.
		\begin{enumerate}[\;\;\rm (a)]
			\item $N$ is integral over $M$.
			\item $c_i(M,F)=c_i(N,F)$ for all $0\leq i\leq d$.
			\item $c_i(M,F)\leq c_i(N,F)$ for all $0\leq i\leq d$.
		\end{enumerate}
		Furthermore, if $\mathcal{N}(M,N)$ is nonempty of dimension $s$, then
		$c_{d-s}(M,F)>c_{d-s}(N,F)$.
	\end{theorem}
	\begin{proof}
		If $d=0$, then $M=N=F$ and there is nothing to prove. Thus we may assume that $d\geq1$.
		For each $\pp\in\operatorname{Min}(R)$, $R/\pp$ is a universally catenary local domain of dimension $d$ and $\mathfrak{s}_\pp(M)\subseteq F/\pp F$ is generically of full rank.

		(a) $\Rightarrow$ (b):
		By \autoref{cor:segre-components}(ii) and \autoref{lem:components}, we may assume that $R$ is a domain.
		Since $N$ is integral over $M$, we have $Z_{M,N}=\varnothing$.
		Therefore, $E=0$ and $L_M\cong L_N$ by \autoref{prop:common-graph}(iii).
		Now \autoref{prop:module-intersection} yields $c_i(M,F)=c_i(N,F)$ for all $0\leq i\leq d$.

		(b) $\Rightarrow$ (c): This implication is clear. 

		(c) $\Rightarrow$ (a):  Suppose that $N$ is not integral over $M$ and set $s:=\dim(\mathcal{N}(M,N))$.
		Since $M$ is generically of full rank, $\mathcal{N}(M,N)$ contains no minimal prime of $R$ and so $0\leq s<d$.
		By \autoref{lem:components}, we have
		$$
		s \;=\; \max \big\lbrace
		\dim\bigl(\mathcal{N}(\mathfrak{s}_\pp(M),\mathfrak{s}_\pp(N))\bigr) \;\mid\; \pp \in {\rm Min}(R)\big\rbrace.
		$$
		Applying \autoref{prop:segre-comparison} with this value of $s$ to each $R/\pp$, we obtain
		$$
		c_{d-s}\bigl(\mathfrak{s}_\pp(M),F/\pp F\bigr)
		\;\geq\; c_{d-s}\bigl(\mathfrak{s}_\pp(N),F/\pp F\bigr),
		$$
		with strict inequality for at least one $\pp\in\operatorname{Min}(R)$.
		Since $w_\pp=\length_{R_\pp}(R_\pp)>0$ for all $\pp\in\operatorname{Min}(R)$, \autoref{cor:segre-components}(ii) yields
		$$
		c_{d-s}(M,F) \;>\; c_{d-s}(N,F).
		$$
		This concludes the proof of the theorem.
	\end{proof}

	In \autoref{thm_main}, it does not suffice to assume that $M$ and $N$ have the same generic rank, as the following example shows. 
	The example below was obtained by adapting \cite[Example~6.10]{CPU}.

	\begin{example}\label{ex:equal-rank}
		Following \cite[Example~6.10]{CPU}, let $R$ be the local ring at the origin of the affine cone over the rational quartic in $\PP^3_{\mathbb{k}}$ parametrized by $(x_0:x_1:x_2:x_3)=(a^4:a^3b:ab^3:b^4)$.
		Consider the ideals
		$$
		I\;:=\; (x_0^2,x_0x_2x_3,x_1^2x_3^2)R \;\subsetneq\; J \;:=\; (x_0^2,x_0x_2,x_0x_3,x_1x_3^2)R.
		$$
		The submodules $M:=Ie_1$ and $N:=Je_1$ of $F:=Re_1\oplus Re_2$ have rank one.
		Since $J$ is not integral over $I$, we obtain that $N$ is not integral over $M$.
		However, the Segre numbers of $M$ and $N$ coincide 
		$$
		\left(c_0(M, F), \, c_1(M, F), \, c_2(M, F)\right) \;=\; \left(4, 8, 14\right) \;=\; \left(c_0(N, F), \, c_1(N, F), \, c_2(N, F)\right)
		$$
		by \autoref{rem_polar_Segre} below and \cite[Example~6.10]{CPU}.
	\end{example}
	
	\begin{remark}
		\label{rem_polar_Segre}
		Let $F:=Re_1\oplus Re_2$ and let $I\subset R$ be an ideal of positive height.
		The Segre numbers of the submodule $M = Ie_1 \subset F$ are precisely the \emph{polar-Segre multiplicities} of $I$ introduced in \cite[Definition~5.2]{CPU}.
		Indeed, since $\Fitt_0(F/M)=0$, we have $C_{M}=\GG_{M}\cong\GG_I[w]$, where $w$ is an indeterminate of degree one given as the class of $te_2$.
		Thus, by \cite[Theorem 2.8]{CR},  \autoref{prop:segre-cycle}(ii) and \autoref{prop:rank-one}, we obtain
		$$
		c_i(M,F) \;=\; \pol{d+1}{d-i}(\GG_I[w]) \;=\; \pol{d}{d-i}(\GG_I) \;=\; m_i(I,R)+c_i(I,R) \;=\; \nu_i(I,R)
		$$
		for all $0 \le i \le d$.
	\end{remark}

	We now deduce \autoref{head:suspension} from \autoref{thm_main}.

	\begin{corollary}\label{cor_main}
		Assume \autoref{setup:modules}. 
		Let $M\subseteq N\subseteq F$ be arbitrary $R$-submodules. Then
		the following conditions are equivalent.
		\begin{enumerate}[\;\;\rm (a)]
			\item $N$ is integral over $M$.
			\item $c_i(M^{\dagger},F^{\dagger})=c_i(N^{\dagger},F^{\dagger})$ for all $1\leq i\leq d+1$.
			\item $c_i(M^{\dagger},F^{\dagger})\leq c_i(N^{\dagger},F^{\dagger})$ for all $1\leq i\leq d+1$.
		\end{enumerate}
	\end{corollary}
	\begin{proof}
		Recall that $R^{\dagger}=R[z]_{(\mm,z)}$ and $Q^{\dagger}=QR^{\dagger}+zF^{\dagger}$ for $Q\in\{M,N\}$.
		The ring $R^{\dagger}$ is equidimensional and universally catenary of dimension $d+1$.
		Since $M^{\dagger}$ agrees with $F^{\dagger}$ on $D(z)$, it is generically of full rank.

		We identify $X$ with the zero section $V(z)\subseteq\Spec(R^{\dagger})$.
		Since $M^{\dagger}_\mathfrak{q} = N^{\dagger}_\mathfrak{q}$ for all $\mathfrak{q} \in D(z)$, it follows that
		$$
		\mathcal{N}(M^{\dagger},N^{\dagger}) \;=\; \mathcal{N}(M,N).
		$$
		The implication (a) $\Rightarrow$ (b) now follows from \autoref{thm_main}, and (b) $\Rightarrow$ (c) is clear.
		Finally, suppose that $N$ is not integral over $M$ and set $s:=\dim(\mathcal{N}(M,N))$.
		By \autoref{thm_main}, we obtain
		$$
		c_{d+1-s}(M^{\dagger},F^{\dagger}) \;>\; c_{d+1-s}(N^{\dagger},F^{\dagger}).
		$$
		Since $0\leq s\leq d$, this proves the implication (c) $\Rightarrow$ (a).
	\end{proof}

	\subsection{The case where \texorpdfstring{$R$}{R} is a domain}\label{subsec:domain-case}
	
	In this subsection, we prove our main results under the assumption that the local ring $R$ is also a domain. 
	We use the following additional setup throughout. 

	\begin{setup}\label{setup:domain}
		Adopt \autoref{setup:modules}. 
		Assume that $R$ is a domain of dimension $d\geq1$ with quotient field $\KK := \Quot(R)$.
		Let $M\subseteq N\subseteq F$ be $R$-submodules such that $M \otimes_R \KK = N\otimes_R \KK = F \otimes_R \KK$.
		Let $\eta$ be the generic point of $X = \Spec(R)$ and set $W:=D(t)\subseteq\widehat{X} = \mathbb{A}_R^1  = \Spec(R[t])$.
	\end{setup}

	The generic fibers of $b_M : \mathcal{B}_M \rightarrow X$ and $b_N : \mathcal{B}_N \rightarrow X$ are canonically identified with $\PP_{\KK}^{r-1}$. 
	Since $tF[t]\subseteq\widehat{M}\subseteq\widehat{N}\subseteq F[t]$, it follows that inverting $t$ yields $\widehat{M}[t^{-1}] = \widehat{N}[t^{-1}] = F[t,t^{-1}]$.
	Thus both projective deformations $\widehat{b}_M : \widehat{\mathcal{B}}_M \rightarrow \widehat{X}$ and $\widehat{b}_N : \widehat{\mathcal{B}}_N \rightarrow \widehat{X}$ restrict to $\PP_W^{r-1}$ over $W$.
	Consider the diagonal morphisms $\Delta_\eta : \PP_\KK^{r-1} \rightarrow  \PP_\KK^{r-1} \times_\KK \PP_\KK^{r-1}$ and $\Delta_W : \PP_W^{r-1} \rightarrow  \PP_W^{r-1} \times_W \PP_W^{r-1}$.
	Taking the following scheme-theoretic closures gives the \emph{common graphs}
	of $M$ and $N$
	$$
	\Gamma_{M,N} \;:=\; \overline{\IM\left(\Delta_\eta\right)} \;\subseteq\; \mathcal{B}_M \times_X \mathcal{B}_N
	$$
	and of $\widehat{M}$  and $\widehat{N}$
	$$
		\widehat{\Gamma}_{M,N} \;:=\; \overline{\IM\left(\Delta_W\right)} \;\subseteq\;
		\widehat{\mathcal{B}}_M\times_{\widehat{X}}\widehat{\mathcal{B}}_N.
	$$
	Let $\tau_1, \tau_2$ be two new variables with bigrading $\bideg(\tau_1) = (1,0)$ and $\bideg(\tau_2) = (0,1)$.
	Consider the bigraded polynomial rings $S[\tau_1,\tau_2]$  and $S[t][\tau_1,\tau_2]$, where elements in $S$ and $S[t]$ have bidegrees $(0,0)$.
	More algebraically, we have the BiProj presentations
	$$
		\Gamma_{M,N} \;=\; \BiProj\bigl(R[M\tau_1,N\tau_2]\bigr) \qquad \text{and} \qquad
		\widehat{\Gamma}_{M,N} \;=\; \BiProj\bigl(R[t][\widehat{M}\tau_1,\widehat{N}\tau_2]\bigr),
	$$
	where $R[M\tau_1,N\tau_2] \subset S[\tau_1, \tau_2]$ and $R[t][\widehat{M}\tau_1,\widehat{N}\tau_2] \subset S[t][\tau_1,\tau_2]$ are bigraded subalgebras generated by $M\tau_1,N\tau_2 \subseteq S[\tau_1,\tau_2] $ and $\widehat{M}\tau_1,\widehat{N}\tau_2 \subseteq S[t][\tau_1,\tau_2]$, respectively.
	
	\begin{remark}
		\label{rem_Z_M,N}
		The natural surjections $\Rees_{R[t]}(\widehat{N}) \twoheadrightarrow \Rees_R(N) \twoheadrightarrow \Rees_R(N)/M\Rees_R(N)$ give the closed immersions $Z_{M, N} \hookrightarrow \mathcal{B}_N \hookrightarrow \widehat{\mathcal{B}}_N$ and the isomorphism $Z_{M, N} \cong \Proj\big(\Rees_{R[t]}(\widehat{N})/(t,K)\big)$, where $K =  \widehat{M}\Rees_{R[t]}(\widehat{N}) \subset \Rees_{R[t]}(\widehat{N})$. 
		We have the equality $(t, K)_j  = K_j$ for all $j \ge 1$ because $tF[t] \subseteq \widehat{M}$.
		Therefore we also obtain the isomorphism 
		$$
		Z_{M, N} \;\cong\; \Proj\left(\Rees_{R[t]}(\widehat{N})/\widehat{M}\Rees_{R[t]}(\widehat{N})\right).
		$$
	\end{remark}
	
	Let $b : \Gamma_{M,N} \rightarrow X$, $\widehat{b} : \widehat{\Gamma}_{M,N} \rightarrow \widehat{X}$, $p_M : \Gamma_{M,N} \rightarrow \mathcal{B}_M$, $p_N : \Gamma_{M,N} \rightarrow \mathcal{B}_N$, $\widehat{p}_M : \widehat{\Gamma}_{M,N} \rightarrow \widehat{\mathcal{B}}_M$ and $\widehat{p}_N : \widehat{\Gamma}_{M,N} \rightarrow \widehat{\mathcal{B}}_N$ be the natural projections. 
	We have the following commutative diagrams
	$$
	\begin{tikzcd}[column sep={10em,between origins}, row sep={5em,between origins}]
		\Gamma_{M,N} \arrow[r,"p_M"] \arrow[d,"p_N"'] \arrow[dr,"b"] &
		\mathcal{B}_M \arrow[d,"b_M"] \\
		\mathcal{B}_N \arrow[r,"b_N"'] & X
	\end{tikzcd}
	$$
	and
	$$
	\begin{tikzcd}[column sep={10em,between origins}, row sep={5em,between origins}]
		\widehat{\Gamma}_{M,N} \arrow[r,"\widehat{p}_M"] \arrow[d,"\widehat{p}_N"'] \arrow[dr,"\widehat{b}"] &
		\widehat{\mathcal{B}}_M \arrow[d,"\widehat{b}_M"] \\
		\widehat{\mathcal{B}}_N \arrow[r,"\widehat{b}_N"'] & \widehat{X}.
	\end{tikzcd}
	$$
	By construction the projections $p_M, p_N, \widehat{p}_M, \widehat{p}_N$ are birational (indeed, over the respective dense open subsets, each map is the restriction of the corresponding projection to the diagonal and hence is an isomorphism).
	More precisely, we provide the following blow-up descriptions. 

	\begin{lemma}\label{lem:graph-blowups}
		Choose $0\ne a\in R$ such that $aN\subseteq M$.
		Then we have the following isomorphisms:
		\begin{enumerate}[\rm (i)]
			\item $\Gamma_{M, N} \;\cong\; \Bl_{V_+\left(aN\Rees_R(M)\right)}(\mathcal{B}_M)$.
			\item $\widehat{\Gamma}_{M, N} \;\cong\; \Bl_{V_+\left(t\widehat{N}\Rees_{R[t]}(\widehat{M})\right)}(\widehat{\mathcal{B}}_M)$.
			\item $\Gamma_{M,N} \;\cong\; \Bl_{Z_{M,N}}(\mathcal{B}_N)$.
			\item $\widehat{\Gamma}_{M, N} \;\cong\; \Bl_{Z_{M,N}}(\widehat{\mathcal{B}}_N)$.
		\end{enumerate}
	\end{lemma}
	\begin{proof}
		(i) Let $\Gamma_{M, aN} := \BiProj\left(R[M\tau_1, aN\tau_2]\right)$.
		Since $a \in R$ is a nonzerodivisor, we get the isomorphism of bigraded $R$-algebras $R[M\tau_1, N\tau_2] \xrightarrow{\;\cong\;} R[M\tau_1, aN\tau_2]$ given by $M\tau_1 \xmapsto{\cdot 1} M\tau_1 $ and $N\tau_2 \xmapsto{\cdot a} aN\tau_2$.
		This yields the isomorphism $\Gamma_{M, aN} \xrightarrow{\;\cong\;} \Gamma_{M, N}$.
		Consider the ideal sheaf $\mathscr{J} = \widetilde{aN\Rees_R(M)} \subset \OO_{\mathcal{B}_M}$.
		By choosing linear elements $\ell_1,\ldots,\ell_\mu \in \Rees_R(M)_1$ that generate $aN \subseteq M \cong \Rees_R(M)_1$, we obtain that $\Gamma_{M, aN}$ is the graph of the rational map $\mathcal{B}_M \dashrightarrow \PP_R^{\mu-1}$ determined by $\ell_1,\ldots,\ell_\mu$.
		Thus we have the equivalent graph description 
		$$
		\Gamma_{M,aN} \;\cong\; \fProj_{\mathcal{B}_M}\left(\bigoplus_{n \ge 0} \mathscr{J}^n \otimes \OO_{\mathcal{B}_M}(n)\right).
		$$
		Finally, we have the isomorphism $\Gamma_{M, aN} \cong  \Bl_{V_+\left(aN\Rees_R(M)\right)}(\mathcal{B}_M)$ (see \cite[Lemma II.7.9]{HARTSHORNE}).
		
		(ii) This part follows similarly to part (i).
		
		(iii) Let $\mathscr{I} = \widetilde{M \Rees_R(N)} \subset \OO_{\mathcal{B}_N}$ be the ideal sheaf of $Z_{M, N} \subseteq \mathcal{B}_N$.
		By choosing linear elements $\ell_1,\ldots,\ell_\mu \in \Rees_R(N)_1$ that generate $M \subseteq N \cong \Rees_R(N)_1$, we obtain that $\Gamma_{M, N}$ is the graph of the rational map $\mathcal{B}_N \dashrightarrow \PP_R^{\mu-1}$ determined by $\ell_1,\ldots,\ell_\mu$.
		Hence we also have the equivalent graph description 
		$$
		\Gamma_{M,N} \;\cong\; \fProj_{\mathcal{B}_N}\left(\bigoplus_{n \ge 0} \mathscr{I}^n \otimes \OO_{\mathcal{B}_N}(n)\right).
		$$
		Then we have the isomorphism $\Gamma_{M, N} \cong  \Bl_{Z_{M,N}}(\mathcal{B}_N)$ (see \cite[Lemma II.7.9]{HARTSHORNE}).
		
		(iv) This part follows similarly to part (iii). 
		Indeed, we use the description of $Z_{M,N}$ given in \autoref{rem_Z_M,N}.	
	\end{proof}
	
	Let $T:=\widehat{b}^{-1}(X)=\operatorname{div}_{\widehat{\Gamma}_{M,N}}(t)$ be the effective Cartier divisor obtained by taking the special fiber of $\widehat{b}$.
	Consider the line bundles  
	$$
	L_M \;:=\; \widehat{p}_M^*(\OO_{\widehat{\mathcal{B}}_M}(1)) \;\cong\; \OO_{\widehat{\Gamma}_{M, N}}(1,0) \qquad \text{and} \qquad L_N \;:=\; \widehat{p}_N^*(\OO_{\widehat{\mathcal{B}}_N}(1)) \;\cong\; \OO_{\widehat{\Gamma}_{M, N}}(0,1).
	$$
	These line bundles are globally generated because $L_M \cong \widehat{M} \OO_{\widehat{\Gamma}_{M, N}}$ and $L_N \cong \widehat{N} \OO_{\widehat{\Gamma}_{M, N}}$.
	Set  $h_M:=c_1(L_M)$ and $h_N:=c_1(L_N)$.
	Notice that the line bundle $L_M\otimes L_N$ is very ample
	over $\widehat{X}$.
	The natural surjection 
	$$
	\frac{R[t][\widehat{M}\tau_1, \widehat{N}\tau_2]}{t R[t][\widehat{M}\tau_1, \widehat{N}\tau_2]} \;\twoheadrightarrow\; R[M\tau_1, N\tau_2]
	$$
	yields the closed immersion $\Gamma_{M,N} \hookrightarrow T$.
	The next proposition shows how we can read Kleiman-Thorup schemes $\KT_M$ and $\KT_N$ and nonreduction locus $\mathcal{N}(M, N)$ from the above graph constructions.

	\begin{proposition}\label{prop:common-graph}
		The following statements hold:
		\begin{enumerate}[\rm (i)]
			\item The special fiber $T$ is equidimensional of dimension $D$.  
			\item $\Gamma_{M,N}$ is the unique component of $T$ dominating $X$ and occurs with multiplicity one.
			By taking pushforwards, we obtain the equalities
			$$
			(\widehat{p}_M)_*\bigl([T]^{T\setminus\Gamma_{M,N}}\bigr)\;=\; \left[\KT_M\right] \qquad \text{ and } \qquad (\widehat{p}_N)_*\bigl([T]^{T\setminus\Gamma_{M,N}}\bigr)\;=\; \left[\KT_N\right].
			$$
			\item The inverse image $E:=\widehat{p}_N^{-1}(Z_{M,N})$ is an effective Cartier divisor such that 
			$$
			T-E \;\ge\; 0 \qquad \text{ and } \qquad L_N \;\cong\; L_M \otimes \OO_{\widehat{\Gamma}_{M,N}}(E).
			$$
		\end{enumerate}
	\end{proposition}	
	\begin{proof}
		(i) We have that $\dim\big(\widehat{\Gamma}_{M,N}\big) = (d+1) + (r-1) = d + r = D+1$ because $\widehat{\Gamma}_{M,N}$ equals the closure of the image of the diagonal morphism $\Delta_W : \PP_W^{r-1} \to \PP_W^{r-1}\times_W \PP_W^{r-1}$.
		Hence the effective Cartier divisor $T$ is equidimensional of dimension $D$.
		
		(ii) After taking the generic fiber over $\eta \in X$, the closed immersion $\Gamma_{M, N} \hookrightarrow T$ becomes the isomorphism $\left(\Gamma_{M, N}\right)_\eta \cong T_\eta$.
		It follows that $\Gamma_{M,N}$ is the unique component of $T$ dominating $X$ and occurs with multiplicity one.
		So we obtain the cycle decomposition 
		$$
		\left[T\right] \;=\; \left[\Gamma_{M, N}\right] \;+\; \left[T\right]^{T\setminus \Gamma_{M, N}}.
		$$
		Let $Q \in \{M, N\}$.
		The projection formula and birationality of $\widehat{p}_Q$ yield
		$$
		(\widehat{p}_Q)_*\left([T]\right) \;=\; (\widehat{p}_Q)_*\left(T \cdot \big[\widehat{\Gamma}_{M,N}\big]\right) \;=\; T \cdot \big[\widehat{\mathcal{B}}_{Q}\big] \;=\; \big[\widehat{b}_Q^{-1}(X)\big].
		$$
		The birationality of $p_Q$ gives
		$
		(\widehat{p}_Q)_*\left([\Gamma_{M,N}]\right) = (p_Q)_*\left([\Gamma_{M,N}]\right) =[\mathcal{B}_Q].
		$
		Therefore, we obtain 
		$$
		(\widehat{p}_Q)_*\bigl([T]^{T\setminus\Gamma_{M,N}}\bigr) \;=\; \big[\widehat{b}_Q^{-1}(X)\big] - \left[\mathcal{B}_Q\right] \;=\; \left[\KT_Q\right]
		$$
		from \autoref{prop:segre-cycle}.
		
		(iii) By \autoref{lem:graph-blowups}(iv), we have the isomorphism 
		$$
		\widehat{\Gamma}_{M, N} \;\cong\; \Bl_{Z_{M,N}}(\widehat{\mathcal{B}}_N).
		$$
		It follows that $E$ is an effective Cartier divisor and that $T-E \ge 0$. 
		Under this isomorphism, we have the identifications
		$$
		\OO_{\Bl_{Z_{M,N}}(\widehat{\mathcal{B}}_N)}(1) \;\cong\; \OO_{\widehat{\Gamma}_{M,N}}(-E) \qquad \text{ and } \qquad L_M \;\cong\; \OO_{\Bl_{Z_{M,N}}(\widehat{\mathcal{B}}_N)}(1) \otimes L_N
		$$	
		(see \cite[Lemma II.7.9]{HARTSHORNE}).	
	\end{proof}
	
	Consider the blow-ups
	$$
	\rho \;:\; B \;:=\; \Bl_{\mm}(X) \;\longrightarrow\; X
	\qquad \text{and} \qquad
	\pi \;:\; Y \;:=\; \Bl_{\mm \OO_{\widehat{\Gamma}_{M,N}}}\bigl(\widehat{\Gamma}_{M,N}\bigr) \;\longrightarrow\; \widehat{\Gamma}_{M,N}.
	$$
	Let $E_\mm$ be the exceptional divisor of $\rho$ and set $h_\mm:=c_1(\OO_B(-E_\mm))$.
	The natural morphism $Y\to B$ pulls back $E_\mm$ to the exceptional divisor of $\pi$.
	On $Y$, we consider the effective Cartier divisor
	$$
	\widetilde{T} \;:=\; \pi^*(T) \;=\; \operatorname{div}_Y(t) \;\subset\; Y.
	$$
	We have that $\widetilde{T}$ is equidimensional of dimension $D$. 
	Write 
	$$
	\widetilde{b} \;:=\; \big(\widehat{b} \circ \pi\big) \times_{\widehat{X}} X \;:\; \widetilde{T} \;\longrightarrow\; X
	$$
	for the base change of $\widehat{b}\circ\pi$ to the zero section $X$ of $\widehat{X}$.
	Restricting the natural morphism $Y\to B$ to $\widetilde{T}$, we obtain the commutative triangle
	$$
	\begin{tikzcd}[column sep={5em,between origins}, row sep={4em,between origins}]
		\widetilde{T} \arrow[rr,"q"] \arrow[dr,"\widetilde{b}"'] & & B \arrow[dl,"\rho"] \\
		& X. &
	\end{tikzcd}
	$$
	Finally, in terms of the following cycle
	$$
	\alpha_{M,N} \;:=\; \big[\widetilde{T}\big]^{\widetilde{b}^{-1}(X\setminus\{\eta\})},
	$$
	we can read the Segre numbers of both $M$ and $N$.
	
	\begin{proposition}\label{prop:module-intersection}
		Let $Q \in \{M, N\}$. 
		Then we have the equalities
		$$
		c_i(Q,F) \;=\; \int_{\widetilde{T}} h_Q^{r+i-1} \, h_\mm^{d-i-1}\,
		E_\mm\cdot \alpha_{M,N}^{\widetilde{b}^{-1}(U)} \qquad \text{for} \qquad 0 \le i \le d-1
		$$
		and 
		$$
		c_d(Q,F) \;=\; \int_{\widetilde{T}} h_Q^D\cdot \alpha_{M,N}^{\widetilde{b}^{-1}(\{\mm\})}.
		$$
	\end{proposition}
	\begin{proof}
		Let $f_Q:=\widehat{p}_Q\circ\pi|_{\widetilde{T}}$. 
		Since $\pi$ is birational, the projection formula for the divisor determined by $t$ gives 
		$$
		\pi_*\bigl([\widetilde{T}]\bigr) \;=\; [T].
		$$
		Taking the parts over $X\setminus\{\eta\}$ and using \autoref{rem:cycle-parts} and
		\autoref{prop:common-graph}(ii), we obtain
		$$
		\pi_*(\alpha_{M,N}) \;=\; [T]-[\Gamma_{M,N}] \qquad\text{and}\qquad
		(f_Q)_*(\alpha_{M,N}) \;=\; [\KT_Q].
		$$
		By taking parts over $\{\mm\}$ and using the projection formula and \autoref{cor:ordinary-intersections}, we obtain 
		$$
		c_d(Q, F) \;=\; \int_{\KT_Q}h_{\KT_Q}^D\left[\KT_Q\right]^{\widehat{b}_Q^{-1}(\{\mm\})} \;=\; \int_{\widetilde{T}} h_Q^D\cdot \alpha_{M,N}^{\widetilde{b}^{-1}(\{\mm\})}.
		$$

		Consider the blow-up $P_Q:=\Bl_{\mm\OO_{\KT_Q}}(\KT_Q)$.
		Then the natural morphism 
		$$
		g \;:\; \widetilde{T} \;\rightarrow\; \widehat{b}_Q^{-1}(X) \times_X B
		$$ 
		yields the equality
		$$
		g_*\left(\alpha_{M, N}^{\widetilde{b}^{-1}(U)}\right) \;=\; \left[P_Q\right];
		$$
		indeed, the equality is clear when we restrict over $U$, and neither side has a component lying over $\mm$.
		Hence by using the projection formula and \autoref{cor:ordinary-intersections}, we obtain 
		$$
		c_i(Q,F) \;=\; \int_{P_Q}h_{\KT_Q}^{r+i-1} \, h_\mm^{d-i-1} \,
		E_\mm\cdot \left[P_Q\right] \;=\; \int_{\widetilde{T}} h_Q^{r+i-1} \, h_\mm^{d-i-1}\,
		E_\mm\cdot \alpha_{M,N}^{\widetilde{b}^{-1}(U)}
		$$
		for all $0 \le i \le d-1$.
	\end{proof}
	
	Finally, we are ready for the main result of this subsection. 
	
	\begin{theorem}[Strict inequality at the nonreduction locus]\label{prop:segre-comparison}
		Assume \autoref{setup:domain}. 
		Let $0\leq s \leq d$ be an integer such that $\dim(\mathcal{N}(M,N))\leq s$.
		Then we get the inequality
		$$
		c_{d-s}(M,F) \;\geq\; c_{d-s}(N,F),
		$$
		with strict inequality if $\dim(\mathcal{N}(M,N))=s$.
	\end{theorem}
	\begin{proof}
		Let $\mathcal{N}:=\mathcal{N}(M,N) \subset X$, and set
		$$
		H \;:=\; \sum_{a+b=D-s-1} h_M^a h_N^b
		\qquad \text{and} \qquad
		\lambda \;:=\; b_*\bigl(H \, E\cdot[\Gamma_{M,N}]\bigr)
		\;=\; \sum_{\pp} n_\pp [V(\pp)].
		$$
		By \autoref{lem:graph-blowups}(iii)(iv), we have that $\widehat{b}(E)=\mathcal{N}$ and that $E|_{\Gamma_{M,N}}=p_N^{-1}(Z_{M,N})$ is an effective Cartier divisor mapping onto $\mathcal{N}$.
		Since $\dim(\mathcal{N})\leq s$, we have $\lambda\in A_s(\mathcal{N}/X)=Z_s(\mathcal{N})$.
		Let 
		$$
		\widetilde{E} \;:=\; \pi^*(E),\qquad  \alpha_U \;:=\; \alpha_{M,N}^{\widetilde{b}^{-1}(U)} \qquad \text{and} \qquad \beta:=H\, \widetilde{E}\cdot\alpha_U \;\in\; A_s(\widetilde{E}/X).
		$$
		By \autoref{prop:common-graph}(iii), we have
		$$
		h_N^{D-s}-h_M^{D-s} \;=\; H(h_N-h_M) \;=\; Hc_1\bigl(\OO_Y(\widetilde{E})\bigr).
		$$
		Therefore, by \autoref{prop:module-intersection}, we obtain
		$$
		c_{d-s}(M,F)-c_{d-s}(N,F) \;=\;
		\begin{cases}
			-\int_{\widetilde{T}} H \, \widetilde{E}\cdot(\alpha_{M,N}-\alpha_U) & \qquad \text{if \;} s=0,\\[4pt]
			-\int_{\widetilde{T}} h_\mm^{s-1} \, E_\mm \cdot \beta & \qquad \text{if \;} s>0.
		\end{cases}
		$$	
			
		If $\dim(\mathcal{N})<s$, then $Z_s(\mathcal{N})=0$ and so $\lambda=0$.
		
		We now prove that $e_s(\lambda)>0$ when $\dim(\mathcal{N})=s$.
		Let $\pp$ be the generic point of an $s$-dimensional component of $\mathcal{N}$. 
		Denote by $\Gamma_{M, N, \pp} := \Gamma_{M, N} \times_X \Spec(R_\pp)$ the localization at $\pp$.
		Then $E \cdot [\Gamma_{M,N,\pp}]$ is a nonzero effective cycle of dimension $D-s-1$ over the closed fiber of $b_\pp : \Gamma_{M, N, \pp} \rightarrow \Spec(R_\pp)$.
		By \autoref{rem_localization}, the equality defining $\lambda$ in $A_s(\mathcal{N}/X)$ localizes to
		$$
		n_\pp\left[\Spec(\kappa(\pp))\right] \;=\; \lambda_\pp
		\;=\; (b_\pp)_*\bigl(H\cdot(E\cdot[\Gamma_{M,N,\pp}])\bigr)
		\;\in\; A_0(\mathcal{N}_\pp/X_\pp) = Z_0(\mathcal{N}_\pp).
		$$
		By the definition of the degree over $\kappa(\pp)$, this gives
		$$
		n_\pp \;=\; \int_{\Gamma_{M, N, \pp}} H \cdot \left(E \cdot [\Gamma_{M,N,\pp}]\right).
		$$
		Since $L_M\otimes L_N$ is very ample on this fiber, we obtain 
		$$
		\int_{\Gamma_{M, N, \pp}} \left(h_M + h_N\right)^{D-s-1} \cdot \left(E \cdot [\Gamma_{M,N,\pp}]\right) \;>\; 0,
		$$ 
		and so $n_\pp > 0$.
		Therefore $e_s(\lambda)>0$, as desired.
		
		To conclude the proof of the theorem, it suffices to show that
		$$
		c_{d-s}(M,F)-c_{d-s}(N,F) \;\geq\; e_s(\lambda).
		$$
		Since $T$ is principal and intersection with $E$ preserves rational equivalence, we obtain
		$$
		E\cdot[T] \;=\; 0 \qquad \text{in} \qquad A_{D-1}(E/X).
		$$
		As $\pi_*(\alpha_{M,N})=[T]-[\Gamma_{M,N}]$, the projection formula yields
		$$
		\widetilde{b}_*\bigl(H\, \widetilde{E}\cdot\alpha_{M,N}\bigr)
		\;=\; -b_*\bigl(H\,E\cdot[\Gamma_{M,N}]\bigr)
		\;=\; -\lambda \quad\in\quad Z_s(\mathcal{N}).
		$$
		We now divide the proof into two cases.
		
		\smallskip
		
		{\sc Case $s=0$.}
		Suppose that $s=0$. 
		Since $\widetilde{E}$ lies over $\mm$, no component of $\alpha_U$ is contained in $\widetilde{E}$, and so $\widetilde{E} \cdot \alpha_U$ is an effective cycle.
		Therefore, we obtain
		$$
		c_d(M,F)-c_d(N,F)
		\;=\; -\int_{\widetilde{T}} H\, \widetilde{E}\cdot(\alpha_{M,N}-\alpha_U)
		\;=\; e_0(\lambda)+\int_{\widetilde{T}} \beta
		\;\geq\; e_0(\lambda),
		$$
		where the last inequality follows because $L_M$ and $L_N$ are globally generated. 
	
		\smallskip
			
		{\sc Case $s > 0$.}
		Suppose now that $s>0$. 
		By the projection formula, we obtain
		$$
		c_{d-s}(M,F)-c_{d-s}(N,F)
		\;=\; -\int_{\widetilde{T}} h_\mm^{s-1} \, E_\mm\cdot\beta
		\;=\; -\int_{B} h_\mm^{s-1} \, E_\mm\cdot q_*(\beta).
		$$
		Since $\alpha_{M,N}-\alpha_U=\alpha_{M,N}^{\widetilde{b}^{-1}(\{\mm\})}$ is supported over $\mm$ and $s > 0$, we obtain
		$$
		\rho_*\bigl(q_*(\beta)\bigr)
		\;=\; \widetilde{b}_*(\beta)
		\;=\; \widetilde{b}_*\bigl(H\, \widetilde{E}\cdot\alpha_{M,N}\bigr)
		\;=\; -\lambda
		\quad \in\quad A_s(\mathcal{N}/X)\;=\; Z_s(\mathcal{N}).
		$$
		
		Write $\alpha_U = \sum_C n_C [C]$.
		For each $C$, let $\delta_C$ be an $s$-cycle representing the class
		$$
		q_*\bigl(H\,\widetilde{E}\cdot[C]\bigr) \;\in\; A_s\bigl(q(C\cap\widetilde{E})/X\bigr).
		$$
		If $C\not\subseteq\widetilde{E}$, then $\widetilde{E}\cdot[C]$ is effective and we may take $\delta_C$ to be effective since $L_M$ and $L_N$ are globally generated.
		On the other hand, suppose that $C\subseteq\widetilde{E}$.
		Since $C$ meets $\widetilde{b}^{-1}(U)$ and $\rho$ is an isomorphism over $U$, the morphism $q(C)\to\widetilde{b}(C)$ is birational.
		Thus we obtain
		$$
		\dim\bigl(q(C)\cap E_\mm\bigr) \;<\; \dim(q(C)) \;=\; \dim\bigl(\widetilde{b}(C)\bigr) \;\leq\; \dim(\mathcal{N}) \;\leq\; s,
		$$
		and so $\delta_C^{E_\mm}=0$.
		Writing $\delta:=\sum_C n_C\delta_C$, we get
		$$
		q_*(\beta) \;=\; \delta_U + \delta_\mm \;\in\; A_s\bigl(\rho^{-1}(\mathcal{N})/X\bigr),
		$$
		where $\delta_U:=\delta^{\rho^{-1}(U)}$ and $\delta_\mm:=\delta^{\rho^{-1}(\{\mm\})}$.
		By construction, $\delta_\mm$ is an effective $s$-cycle.
		Since $s>0$, we have $\rho_*(\delta_\mm)=0$ and so $\rho_*(\delta_U)=-\lambda$ in $Z_s(\mathcal{N})$.
		Finally, applying \cite[Lemma~3.7]{CC} to $\delta_U$ and using $E_\mm\cdot\delta_\mm=-h_\mm\cdot\delta_\mm$, we obtain
		\begin{align*}
			c_{d-s}(M,F)-c_{d-s}(N,F) &\;=\; -\int_{B} h_\mm^{s-1} \, E_\mm\cdot (\delta_U+\delta_\mm) \\
			&\;=\; -e_s\left(\rho_*(\delta_U)\right) + \int_B h_\mm^s\cdot \delta_\mm
			\;\geq\; e_s(\lambda),
		\end{align*}
		where the last inequality follows because $\OO_B(-E_\mm)|_{E_\mm}$ is very ample.
		This concludes the proof of the theorem. 
	\end{proof}

	\section*{Acknowledgments}
	The author received support from NSF grant DMS-2502321 and Simons Foundation Travel Support for Mathematicians Award MPS-TSM-00013551.

	\smallskip
	\noindent\textbf{Use of artificial intelligence.}
	The author has been working on this project for at least two years.
	The problem, the main construction, and the guiding ideas of this paper originate in the author's previous research~\cite{CRRelative2023,CR,CPU, CRMixedSegre,CRSegreClasses, CC}.
	The author used OpenAI's ChatGPT and Codex to explore mathematical arguments, develop and verify portions of the proofs, and revise the exposition.
	The author takes full responsibility for the contents of this paper.

\renewcommand{\bibliofont}{\footnotesize\setstretch{1.15}}
\bibliographystyle{amsalpha}
\bibliography{fitting_rees_references}

\end{document}